\documentclass[10pt, b5paper]{article}
\usepackage[T1]{fontenc}
\usepackage[utf8]{inputenc}
\usepackage{amsmath,amssymb,amsthm}
\usepackage[margin=2.5cm]{geometry}
\usepackage{booktabs}
\usepackage{url}
\DeclareMathOperator{\E}{E}
\DeclareMathOperator{\Var}{Var}
\DeclareMathOperator{\Pois}{Pois}
\newcommand{\Cat}{\mathrm{Cat}}
\newcommand{\K}{\mathcal K}
\newcommand{\Ep}{\widetilde\E}
\newcommand{\Z}{\mathbb Z}
\newcommand{\Q}{\mathbb Q}

\newtheorem{theorem}{Theorem}[section]
\newtheorem{lemma}[theorem]{Lemma}
\newtheorem{proposition}[theorem]{Proposition}
\newtheorem{corollary}[theorem]{Corollary}

\newtheorem{mainthm}{Theorem}

\theoremstyle{remark}

\title{Exact moments of discrete total variation\\ in sparse multinomial histograms}
\author{
Neven Elezovi\'c\\
Department of Applied Mathematics,\\
Faculty of Electrical Engineering and Computing,\\
University of Zagreb, 10000 Zagreb, Croatia\\
\texttt{neven.elezovic@fer.hr}
}
\date{}

\begin{document}
\maketitle

\begin{abstract}
Throw $N$ labelled balls independently and uniformly into $n$ cells in a row, and let $d$
be the sum of the absolute differences between the occupancies of neighbouring cells.
For a fixed number of balls we describe $d$ exactly as a function of the reciprocal
number of cells. When there are more cells than balls, every point probability of the
defect $2N-d$ is a polynomial in $1/n$. Counting runs of occupied cells identifies
the leading coefficients; at the positive even defect values they are unsigned Lah
numbers. For any number of cells, the mean, second moment and variance of $d$ are
polynomials in $1/n$ of exact degrees $N$, $N$ and $2N$. The coefficients of the mean
are given by Catalan numbers, and the leading coefficient of the variance is, up to sign
and a factor depending only on $N$, the square of a Catalan number. From order two
onwards, each coefficient of the second moment is, apart from a binomial coefficient and
a factor eight, an integer quadratic polynomial in $N$. The denominators of the variance
coefficients are controlled by small primes, with an exact statement at odd prime orders.
The proofs use Poissonization with exact coefficient inversion. For unequal cell
probabilities we give the mean and variance up to second order in the largest cell
probability.
\end{abstract}

\medskip\noindent\textbf{Keywords.} Discrete total variation, occupancy, runs, Catalan numbers,
Lah numbers, integer-valued polynomials, Poissonization.

\medskip\noindent\textbf{MSC 2020.} 05A15, 05A19, 11B65, 60C05, 62E15.

\section{Introduction}

Let $N\ge1$ labelled observations fall independently into $n\ge2$ cells arranged in a
row, and let $X=(X_1,\ldots,X_n)$ be the cell counts. Put
\[
	D_j=X_{j+1}-X_j,\qquad d=\sum_{j=1}^{n-1}|D_j|.
\]
Under the uniform law, each observation chooses each cell with probability $p=1/n$.
The statistic $d$ is used in outlier detection and uniformity
testing~\cite{banic_elezovic_tvor,banic_elezovic_ct}. Here $N$ is fixed and we describe
$d$ exactly as a function of $p$. Since $0\le d\le 2N$ and $d=2N$ with probability
tending to one as $n\to\infty$, the natural object is the defect $L=2N-d$.

\subsection*{Main results}

The unsigned Lah number $\operatorname{Lah}(N,r)=\binom{N-1}{r-1}N!/r!$ counts the
partitions of $N$ labelled objects into $r$ nonempty linearly ordered lists.

\begin{mainthm}[Polynomial defect law; Proposition~\ref{prop:defect-law}]\label{thm:A}
	Let $N\ge1$ and $n\ge N+1$. Under the uniform law every point probability of $L$ is
	a polynomial in $p$ of degree at most $N$. As $p\to0$,
	\begin{align*}
		\Pr(L=2k)&=\operatorname{Lah}(N,N-k)\,p^k+O_N(p^{k+1}),&&1\le k<N,\\
		\Pr(L=2k-1)&=2\binom{N-1}{k-1}\frac{N!}{(N-k)!}\,p^k+O_N(p^{k+1}),&&1\le k\le N.
	\end{align*}
\end{mainthm}

The proof enumerates patterns of runs of occupied cells. At leading order every occupied
cell holds one observation, and the runs, read from left to right, are the lists of a
Lah partition. The condition $n\ge N+1$ cannot be dropped (Section~\ref{sec:defect}).

Write $\Cat_k=\binom{2k}k/(k+1)$, and let $c_j=[p^j]\Var(d)$.

\begin{mainthm}[Exact moments; Theorem~\ref{thm:all-orders}, Lemma~\ref{lem:top},
Section~\ref{ssec:coefficients}]\label{thm:B}
	For every $N\ge1$ and every $n\ge2$,
	\[
		\E(d)=2N(1-p)\sum_{j=0}^{N-1}(-1)^j\Cat_j\binom{N-1}{j}p^j .
	\]
	The second moment $\E(d^2)$ and the variance $\Var(d)$ are polynomials in $p$ with
	explicit coefficients, given in \eqref{eq:Mj} and \eqref{eq:cj}. The polynomials
	$\E(d)$, $\E(d^2)$ and $\Var(d)$ have exact degrees $N$, $N$ and $2N$, and the
	leading coefficient of $\Var(d)$ is $-4N^2\Cat_{N-1}^2$. In particular
	$\Var(d)=2N(2N-1)p-4N(3N^2-4N+2)p^2+O_N(p^3)$.
\end{mainthm}

For the cyclic statistic $d^c=d+|X_n-X_1|$ the factor $1-p$ disappears; see
\eqref{eq:dc-catalan}. The coefficients of $\E(d^2)$ involve the numbers $\K_j$ of \eqref{eq:K-def}, the binomial
convolutions $\sum_i\binom ji\Cat_i\Cat_{j-i}$ of Catalan numbers. They form sequence
A014330 in~\cite{oeis}.
Lemma~\ref{lem:K-rec} gives a self-contained proof of their recorded three-term
recurrence.

\begin{mainthm}[Arithmetic of the coefficients; Proposition~\ref{prop:integrality},
Corollary~\ref{cor:variance-den}]\label{thm:C}
	Let $M_j=[p^j]\E(d^2)$.
	\begin{enumerate}
	\item[(i)] For $j\ge2$, $M_j=8(-1)^j\binom NjQ_j(N)$, where $Q_j\in\Z[N]$ is an explicit
	quadratic polynomial with leading coefficient $\K_j/2$.
	\item[(ii)] For $j\ge2$, $(j!/8)\,c_j$ is a polynomial in $\Z[N]$ divisible by the
	falling factorial $(N)_{\lceil j/2\rceil}$. For an odd prime $\ell$,
	$(\ell!/8)\,c_\ell\equiv N\,(N)_\ell\pmod{\ell\,\Z[N]}$, so $\ell$ divides the
	denominator of the rational content of $c_\ell/(N)_{\lceil \ell/2\rceil}$ exactly once.
	\end{enumerate}
\end{mainthm}

The integrality in Theorem~\ref{thm:C} is not visible in the formulas. The coefficients
of the adjacent-pair moment are alternating sums of rational numbers with factorial
denominators. Their integrality comes from integers $\omega_k$ defined in
Section~\ref{sec:integrality}, and these are integers because $x+y+z$ divides
$\gcd(x,y,z)\,(x+y+z)!/(x!\,y!\,z!)$. Part~(ii) shows that $j!$ controls the
denominators of the variance coefficients and that this control is exact at odd primes.
Modulo a prime $\ell$, the computation reduces to the congruence $\Cat_\ell\equiv2$ and
to a single lattice point.

\subsection*{Relation to earlier work}

Bani\'c and Elezovi\'c~\cite{banic_elezovic_p1,banic_elezovic_p2,banic_elezovic_p3} study
$d$ for fixed $n$ and large $N$, and~\cite{banic_elezovic_p5} treats the cyclic statistic.
Part~1~\cite[Theorem~3.2]{banic_elezovic_p1} gives the exact mean as a finite sum, which we
recover in Section~\ref{sec:main}. Part~2~\cite{banic_elezovic_p2} gives the exact
decomposition of $\Var(d)$ into per-edge, adjacent-pair and disjoint-pair terms for all
finite $n$ and $N$. Its Corollary~4.3 and Proposition~4.2 give the disjoint-pair moment in
closed form, which is the finite sum \eqref{eq:disj-closed} of Proposition~\ref{prop:disj-closed},
written in another variable. Part~3~\cite{banic_elezovic_p3} treats the mean under a
general distribution. Thus exact values of $\E(d)$ and $\Var(d)$ for given $n$ and $N$
are available in~\cite{banic_elezovic_p1,banic_elezovic_p2}. What is new here is the
structure of these quantities as polynomials in $1/n$: the explicit coefficients, the exact
degrees and the sign of the top coefficient (Theorem~\ref{thm:B}), the integrality and
denominator results (Theorem~\ref{thm:C}), and the polynomial defect law
(Theorem~\ref{thm:A}). The paper is self-contained.

Section~\ref{sec:defect} treats the defect and proves Theorem~\ref{thm:A}.
Section~\ref{sec:poissonization} introduces independent Poisson counts and the Catalan
coefficients, Section~\ref{sec:main} proves Theorem~\ref{thm:B}, and
Section~\ref{sec:integrality} proves Theorem~\ref{thm:C}. Section~\ref{sec:general-null}
extends the exact coefficient inversion to unequal cell probabilities
(Proposition~\ref{prop:general-exact}) and gives the mean and variance up to
$O_N(\varepsilon^2)$ (Proposition~\ref{prop:general-null} and
Corollary~\ref{cor:smooth}). Appendix~\ref{app:tables} contains coefficient tables and the finite
part of the proof of Lemma~\ref{lem:top}, and Appendix~\ref{app:disjoint} treats the
disjoint term.

\section{The defect and its distribution}\label{sec:defect}

For any nonnegative counts, the identity $|u-v|=u+v-2\min(u,v)$ gives
\begin{equation}\label{eq:min-identity}
	L=X_1+X_n+2\sum_{j=1}^{n-1}\min(X_j,X_{j+1}).
\end{equation}
Each interior count appears twice in $\sum_j(X_j+X_{j+1})$, and each boundary count
appears once. This accounts for $X_1+X_n$ in \eqref{eq:min-identity}.
In particular, $0\le d\le2N$. Equality at the upper bound holds exactly when both boundary
cells are empty and no two occupied cells are adjacent. Several observations in one isolated
interior cell contribute the same amount to $d$ as the same number of isolated single observations.

There is also a level-set interpretation. Pad the histogram by $X_0=X_{n+1}=0$ and let $R_k$
count the runs of consecutive indices for which $X_i\ge k$. For any two counts, their
absolute difference equals the number of positive integer levels that separate them.
Summing over the padded edges counts two boundaries for each run, so
\begin{equation}\label{eq:level-set}
	d+X_1+X_n=2\sum_{k\ge1}R_k .
\end{equation}
This is the one-dimensional discrete form of the coarea (layer-cake) formula: the total
variation of the padded sequence is the sum over levels of the number of boundary points
of its superlevel sets.

Write $p=1/n$. The unsigned Lah number
\[
	\operatorname{Lah}(N,r)=\binom{N-1}{r-1}\frac{N!}{r!},
	\qquad 1\le r\le N,
\]
counts partitions of $N$ labelled objects into $r$ lists. The order within
each list matters. To count the partitions, arrange the labels in a row,
choose $r-1$ cuts among the $N-1$ gaps, and divide by $r!$ to forget the
order of the lists.

\begin{proposition}[Polynomial defect law and leading coefficients]\label{prop:defect-law}
	Under the uniform law, let $N\ge1$ and $n\ge N+1$. Then each point probability
	of $L$ is a polynomial in $p$ of degree at most $N$. As $p\to0$,
	\begin{align}
		\Pr(L=2k)&=\operatorname{Lah}(N,N-k)p^k+O_N(p^{k+1}),
		&&1\le k<N,\label{eq:defect-even}\\
		\Pr(L=2k-1)&=2\binom{N-1}{k-1}\frac{N!}{(N-k)!}p^k+O_N(p^{k+1}),
		&&1\le k\le N.\label{eq:defect-odd}
	\end{align}
\end{proposition}

\begin{proof}
	Record the positive counts from left to right, the breaks between runs of occupied
	cells, and which of the two boundary cells are occupied. Let $w$ be the number of
	occupied cells, $r$ the number of runs, and $b$ the number of occupied boundary cells.
	By \eqref{eq:min-identity}, all placements of a given pattern have the same defect.
	The runs are separated by $r-1$ nonempty gaps. There is also one nonempty end gap
	for each empty boundary cell. A pattern with no gap would fill all $n$ cells, which
	is impossible because $n>N\ge w$. Otherwise, distributing $n-w$ empty cells among
	the $r+1-b$ gaps in positive amounts gives $\binom{n-w-1}{r-b}$ placements.
	Since $n-w-1\ge0$, this binomial coefficient is a polynomial in $n$ that vanishes
	exactly when there are too few empty cells. This is the first use of $n>N$: for
	$n\le w$ the polynomial need not vanish, and the pattern with $w=n$ is not counted.

	For each placement with positive counts $x_1,\ldots,x_w$, there are
	$N!/\prod_i x_i!$ assignments of the $N$ labels, each of probability $p^N$.
	Summing over the finitely many patterns of a given defect proves polynomiality.
	A pattern with parameters $r,b$ starts at order $p^s$, where $s=N-r+b$,
	because the binomial coefficient has degree $r-b$ in $n$.

	To find the patterns at that order, use \eqref{eq:level-set}.
	Let $b_j$ count the boundary cells with count at least $j$, and put
	$\rho=\sum_{j\ge2}R_j$. Each run at level $j$ can meet at most one boundary,
	because at least one cell is empty; this is the second use of $n>N$. Hence
	$b_j\le R_j$. As $R_1=r$ and $b_1=b$, the identity gives
	\[
		L=2s-b-\sum_{j\ge2}(2R_j-b_j)\le 2s-b-\rho.
	\]
	Both defects $2k$ and $2k-1$ require $s\ge k$. For $L=2k$ and $s=k$,
	we must have $b=\rho=0$. Thus the $N$ occupied cells each contain one
	observation, and their $N-k$ runs avoid both boundaries. For $L=2k-1$
	and $s=k$, \eqref{eq:min-identity} requires an occupied boundary cell,
	since the defect is even when both boundary cells are empty.
	The bound then gives $b=1$ and $\rho=0$. In this case the $N-k+1$ runs of
	singly occupied cells touch exactly one boundary. Conversely, these two
	patterns give the stated defects by \eqref{eq:level-set}.

	For $r$ runs of singly occupied cells, there are $\binom{N-1}{r-1}$ choices
	of their lengths in left-to-right order, and $N!$ label assignments at
	each placement. The leading placement factor is $n^{r-b}/(r-b)!$.
	For the even defect, $r=N-k$ and $b=0$, so the leading coefficient is
	$\operatorname{Lah}(N,r)$. For the odd defect, $r=N-k+1$ and $b=1$,
	and either boundary can be chosen. These counts give \eqref{eq:defect-even}
	and \eqref{eq:defect-odd}.
\end{proof}

At $k=1$ these formulas give $\Pr(L=1)=2Np+O_N(p^2)$ and
$\Pr(L=2)=N(N-1)p+O_N(p^2)$, with the second probability zero when $N=1$.
They come from one observation in a boundary cell and from two observations in
adjacent cells.

The hypothesis $n\ge N+1$ cannot be dropped. Already for $n=N$ the polynomials of
Proposition~\ref{prop:defect-law} differ from the true probabilities for most defect
values; for $N=2,3,4,5$ they are wrong at $4$, $7$, $8$ and $11$ of the $2N+1$ values
$0,1,\ldots,2N$. In contrast, the moment formulas of Theorem~\ref{thm:all-orders} hold
for every $n\ge2$.

\section{Independent Poisson counts}\label{sec:poissonization}

We first take independent counts of law $\Pois(t)$ and use $\Ep_t$ for expectation
in this model. Their sum has law $\Pois(nt)$. Given that the sum is $N$, the counts have the
uniform multinomial law. Indeed, dividing the product of the Poisson masses by the mass of
the sum leaves $N!/(n^N\prod_i x_i!)$ when $\sum_i x_i=N$.

Write $(N)_k=N(N-1)\cdots(N-k+1)$ with $(N)_0=1$.
For a function $\phi(t)=\sum_{k\ge0}\phi_k t^k$, define
\[
	\mathcal T_{N,p}\phi=\sum_{k=0}^N (N)_k p^k \phi_k.
\]
If $\Phi$ is a function of the counts with multinomial expectations of at most exponential
growth in $N$, conditioning on the total gives
\begin{equation}\label{eq:depoiss}
	\E_N \Phi=\frac{N!}{n^N}[t^N]\bigl(e^{nt}\Ep_t \Phi\bigr)
	=\mathcal T_{N,p}(\Ep_t \Phi).
\end{equation}
For the first equality, multiply the Poisson mixture for $\Ep_t \Phi$ by $e^{nt}$
and take its $N$th coefficient. For the second, the term $\phi_k t^k$ is multiplied
by $(nt)^{N-k}/(N-k)!$. The prefactor $N!/n^N$ turns this into $(N)_k p^k \phi_k$.
The growth condition ensures that the mixture is entire. It holds for both $\Phi=d$ and $\Phi=d^2$
by \eqref{eq:min-identity}. This coefficient inversion is the usual exact
de-Poissonization~\cite{gonnet_munro1984}. It is exact for every $n\ge2$.

Let $U,V,W$ be independent $\Pois(t)$ variables and set
\begin{equation}\label{eq:local-moments}
	m(t)=\E|U-V|,\qquad \psi(t)=\E\bigl(|U-V|\,|U-W|\bigr),\qquad \nu(t)=m(t)^2.
\end{equation}
In the Poisson model, $\E D_j^2=2t$. Two adjacent edges share a count, so their product
of absolute differences has mean $\psi(t)$. Two disjoint edges use four independent
counts, so the corresponding mean is $\nu(t)$. In the square of $d$, each unordered
pair occurs twice. There are $n-2$ adjacent pairs, and the number of disjoint pairs is
$\binom{n-1}2-(n-2)=(n-2)(n-3)/2$. Therefore
\begin{align}
	\Ep_t d&=(n-1)m(t),\label{eq:Ed-pois}\\
	\Ep_t d^2&=2(n-1)t+2(n-2)\psi(t)+(n-2)(n-3)\nu(t).\label{eq:Ed2-pois}
\end{align}
This is the Poissonized form of the exact three-term decomposition of $\Var(d)$ into
per-edge, adjacent-pair and disjoint-pair terms in~\cite[(3.2)]{banic_elezovic_p2}.

The one-edge mean has a Catalan series. The following derivation will also be used for the
coefficients of the product moment of disjoint edges.
\begin{lemma}[The one-edge mean]\label{lem:mk}
	Let $I_j$ be the modified Bessel function of the first kind of order $j$. Then
	\begin{equation}\label{eq:m-bessel}
		m(t)=2t e^{-2t}\bigl(I_0(2t)+I_1(2t)\bigr),\qquad
		m'(t)=2e^{-2t}I_0(2t).
	\end{equation}
	In particular $m_0=0$ and
	\begin{equation}\label{eq:mk}
		m_k=[t^k]m(t)=2(-1)^{k-1}\frac{\Cat_{k-1}}{(k-1)!}
		\qquad(k\ge1).
	\end{equation}
\end{lemma}

\begin{proof}
	The difference of two independent $\Pois(t)$ variables has probabilities
	$e^{-2t}I_{|j|}(2t)$ at $j\in\mathbb Z$~\cite{irwin1937,skellam1946}.
	In the sum $m(t)=2e^{-2t}\sum_{j\ge1}jI_j(2t)$, use
	$jI_j(2t)=t(I_{j-1}(2t)-I_{j+1}(2t))$. The terms with index at least $2$
	cancel, which leaves the first formula.

	When $U_1,\ldots,U_r$ are independent $\Pois(t)$ variables and $F$ grows at most
	polynomially, differentiation of the Poisson series gives
	\[
		\frac{d}{dt}\E F(U_1,\ldots,U_r)
		=\E\sum_{i=1}^{r}\Delta_i F(U_1,\ldots,U_r).
	\]
	Here $\Delta_i$ increments the $i$th argument by one and subtracts the old value.
	Indeed, the derivative of the Poisson mass at $x$ is the mass at $x-1$ minus
	the mass at $x$, with the mass at $-1$ set to zero. Shifting the first sum gives
	the forward difference. For $F(x,y)=|x-y|$, the two differences sum to
	$|x-y+1|+|x-y-1|-2|x-y|=2\mathbf 1_{\{x=y\}}$.
	This gives the formula for $m'(t)$.

	To get the coefficients, the tie probability is the constant term in
	$\exp(t(z+z^{-1}-2))$. For each $k\ge0$,
	\[
		[z^0](z+z^{-1}-2)^k=[z^k](z-1)^{2k}
		=(-1)^k\binom{2k}{k}.
	\]
	Thus $[t^k]m'(t)=2(-1)^k\binom{2k}{k}/k!$. Integrating from $0$ to $t$
	and using $m(0)=0$ yields \eqref{eq:mk}.
\end{proof}

Equivalently, \eqref{eq:mk} follows from Penson's exponential generating function
\[
	\sum_{k\ge0}\Cat_k\frac{x^k}{k!}=e^{2x}\bigl(I_0(2x)-I_1(2x)\bigr),
\]
recorded in sequence A000108 of~\cite{oeis}. Put $x=-t$. Since $I_0$ is even and $I_1$
is odd, the first formula in \eqref{eq:m-bessel} becomes
$m(t)=2t\sum_{k\ge0}\Cat_k(-t)^k/k!$.

For the square of the mean, put
\begin{equation}\label{eq:K-def}
	\K_j=\sum_{i=0}^j\binom ji\Cat_i\Cat_{j-i}\qquad(j\ge0).
\end{equation}
This is sequence A014330 of~\cite{oeis}, where the exponential generating function
$\bigl(\sum_i\Cat_ix^i/i!\bigr)^2$ is also listed. The recurrence in the next lemma is
recorded there without proof. We give a short self-contained proof; it is used in the
proof of Lemma~\ref{lem:top}.

\begin{lemma}[A recurrence for $\K_j$]\label{lem:K-rec}
	The numbers $\K_j$ satisfy $\K_0=1$, $\K_1=2$ and
	\begin{equation}\label{eq:K-recurrence}
		(j+1)(j+2)\K_j=4(3j^2+j-1)\K_{j-1}-32(j-1)^2\K_{j-2}
		\qquad(j\ge2).
	\end{equation}
\end{lemma}

\begin{proof}
	Put $y(x)=\sum_{i\ge0}\Cat_i x^i/i!$ and
	$Y=y^2=\sum_{j\ge0}\K_j x^j/j!$. The Catalan recurrence
	$(i+2)\Cat_{i+1}=(4i+2)\Cat_i$ gives $xy''+(2-4x)y'-2y=0$ by comparing
	coefficients. In the form $y''=gy'+hy$, the two coefficients are
	$g=4-2/x$ and $h=2/x$. Differentiate $Y=y^2$ twice to obtain
	$Y''=2(y')^2+gY'+2hY$. One more derivative and substitution of
	$y''=gy'+hy$ gives
	\[
		Y'''=3gY''+(g'+4h-2g^2)Y'+(2h'-4gh)Y.
	\]
	Here one uses $4y'y''=4g(y')^2+2hY'$ and eliminates $(y')^2$ with the
	formula for $Y''$. Substituting $g,h$ and multiplying by $x^2$ gives
	\[
		x^2Y'''+(6x-12x^2)Y''+(32x^2-40x+6)Y'+(32x-12)Y=0.
	\]
	The coefficient of $x^i/i!$ in $x^rY^{(s)}$ is $(i)_r\K_{i-r+s}$.
	For $i\ge1$, the equation therefore has coefficient
	\[
		(i+2)(i+3)\K_{i+1}-4(3i^2+7i+3)\K_i+32i^2\K_{i-1}.
	\]
	Setting $j=i+1$ gives \eqref{eq:K-recurrence}.
\end{proof}

With $\nu_k=[t^k]\nu(t)$, the Cauchy product of \eqref{eq:mk} in Lemma~\ref{lem:mk} gives
\begin{equation}\label{eq:nuk}
	\nu_0=\nu_1=0,\qquad \nu_k=4(-1)^k\frac{\K_{k-2}}{(k-2)!}\quad(k\ge2).
\end{equation}
Indeed, the terms of $[t^k]m^2$ have indices $i,j\ge1$ with $i+j=k$.
Setting $r=i-1$ and $s=j-1$ converts their factorials to
$1/(r!\,s!)=\binom{k-2}{r}/(k-2)!$, and all their signs are $(-1)^k$.

For the adjacent moment, write $\psi_k=[t^k]\psi(t)$. The triple Poisson series gives
\begin{equation}\label{eq:psik}
	\psi_k=\sum_{q=0}^{k}\frac{(-3)^{k-q}}{(k-q)!}\,G_q,\qquad
	G_q=\sum_{\substack{x,y,z\ge0\\x+y+z=q}}
		\frac{|x-y|\,|x-z|}{x!\,y!\,z!}.
\end{equation}
Here $e^{-3t}\sum_{q\ge0}G_qt^q=\psi(t)$ by independence. This immediately gives
$\psi_0=0$, $\psi_1=1$, $\psi_2=0$, $\psi_3=2$. For the sign of the top
coefficient, we will use the bound
\begin{equation}\label{eq:psik-bound}
	|\psi_k|\le \frac{k}{3}\frac{6^k}{k!}\qquad(k\ge1).
\end{equation}
To prove it, write $G_q=(3^q/q!)\E(|U-V||U-W|)$, where $(U,V,W)$ is
multinomial with $q$ trials and equal probabilities. By Cauchy--Schwarz
and symmetry, $\E(|U-V||U-W|)\le\E(U-V)^2$. The difference $U-V$
is a sum of $q$ independent variables taking $-1,0,1$ with equal
probabilities, so $\E(U-V)^2=2q/3$. Substituting
$G_q\le (2q/3)3^q/q!$ into \eqref{eq:psik} bounds $|\psi_k|$ by
$(2\cdot3^{k-1}/k!)\sum_q\binom{k}{q}q$. Since the sum is $k2^{k-1}$,
this gives \eqref{eq:psik-bound}.

\section{Exact polynomials in the reciprocal number of cells}\label{sec:main}

\begin{theorem}[Uniform moments]\label{thm:all-orders}
	For every $N\ge1$ and every $n\ge2$, with $p=1/n$, the mean and second moment of $d$ are
	\begin{align}
		\E(d)&=(1-p)\sum_{k=1}^{N}(N)_k m_k p^{k-1},\label{eq:Ed-exact}\\
		\E(d^2)&=2N(1-p)+2(1-2p)\sum_{k=1}^N(N)_k\psi_kp^{k-1}\notag\\
		&\quad+(1-2p)(1-3p)\sum_{k=2}^N(N)_k\nu_kp^{k-2}.\label{eq:Ed2-exact}
	\end{align}
	The polynomials $\E(d)$ and $\E(d^2)$ have degree exactly $N$.
	The variance has degree exactly $2N$, with leading coefficient
	$-4N^2\Cat_{N-1}^2$.
\end{theorem}

The formulas hold also for $n\le N$, because the inversion \eqref{eq:depoiss} is exact
for every $n\ge2$. This contrasts with Proposition~\ref{prop:defect-law}, where $n\ge N+1$
is needed.

\begin{proof}[Proof of the moment formulas and degree bounds]
	Apply \eqref{eq:depoiss} to \eqref{eq:Ed-pois} and \eqref{eq:Ed2-pois}.
	The factors $n-1$, $2(n-2)$ and $(n-2)(n-3)$ become
	$(1-p)/p$, $2(1-2p)/p$ and $(1-2p)(1-3p)/p^2$, respectively.
	The lowest powers in $\mathcal T_{N,p}m$, $\mathcal T_{N,p}\psi$ and
	$\mathcal T_{N,p}\nu$ are at least $p$, $p$ and $p^2$, so the denominators cancel.
	The diagonal term is $2(n-1)Np=2N(1-p)$.

	Both moments thus have degree at most $N$. The only contribution to $p^N$
	in the mean is $-N!m_N=2(-1)^N N\Cat_{N-1}$, which is nonzero.
	For $N\ge2$, the coefficient of $p^N$ in the second moment is
	\begin{equation}\label{eq:MN}
		[p^N]\E(d^2)=N!(6\nu_N-4\psi_N).
	\end{equation}
	Indeed, the two sums in \eqref{eq:Ed2-exact} contribute through their last terms,
	multiplied by $-4p$ and $6p^2$. For $N=1$ the second moment is $4-6p$.
	The next lemma proves nonvanishing in \eqref{eq:MN}.
	Finally, $\E(d)^2$ has degree $2N$ and $\E(d^2)$ has degree at most $N$.
	Subtracting gives the claimed leading coefficient of the variance.
\end{proof}

\begin{lemma}[The top coefficient of the second moment]\label{lem:top}
	For $N\ge2$, $6\nu_N-4\psi_N$ is nonzero and has sign $(-1)^N$.
\end{lemma}

\begin{proof}
	The proof is analytic for $N\ge23$ and computer-assisted for $2\le N\le22$.
	By \eqref{eq:nuk}, $\nu_N$ has sign $(-1)^N$. It is enough to show
	$3|\nu_N|>2|\psi_N|$. By \eqref{eq:nuk} and \eqref{eq:psik-bound},
	multiplication by $3N!/(2N)$ reduces the comparison to the sufficient
	condition
	\begin{equation}\label{eq:top-sufficient}
		18(N-1)\K_{N-2}>6^N.
	\end{equation}
	We use the recurrence of Lemma~\ref{lem:K-rec} to show that $\K_j\ge6\K_{j-1}$ for
	$j\ge11$. It holds at $j=11$, since $\K_{11}=13\,002\,840$ and
	$\K_{10}=2\,123\,720$. For $j\ge12$, the induction hypothesis
	$\K_{j-2}\le\K_{j-1}/6$ gives
	\begin{align*}
		(j+1)(j+2)\K_j
		&\ge\left(4(3j^2+j-1)-\frac{16}{3}(j-1)^2\right)\K_{j-1}\\
		&=\left(6(j+1)(j+2)+\frac{2}{3}(j^2-5j-32)\right)\K_{j-1}.
	\end{align*}
	The last quadratic is positive for $j\ge12$, which completes the induction.

	Condition \eqref{eq:top-sufficient} holds at $N=23$, since
	$18\cdot22\cdot\K_{21}=878\,900\,417\,311\,416\,192>6^{23}$.
	From $N$ to $N+1$ its left-hand side is multiplied by
	$\frac{N}{N-1}\frac{\K_{N-1}}{\K_{N-2}}\ge6$, using the bound just proved.
	Its right-hand side is multiplied by $6$. Thus the condition holds for
	every $N\ge23$.

	For $2\le N\le22$ the sign is verified by computer, in exact integer arithmetic;
	the integers checked are described in Appendix~\ref{app:tables}.
\end{proof}

\subsection{Coefficients and the first two orders}\label{ssec:coefficients}

Write $e_j=[p^j]\E(d)$, $M_j=[p^j]\E(d^2)$ and $c_j=[p^j]\Var(d)$.
With $\Cat_{-1}=0$, the formulas in Theorem~\ref{thm:all-orders} give
\begin{align}
	e_j&=2N(-1)^j\left[\Cat_j\binom{N-1}{j}+\Cat_{j-1}\binom{N-1}{j-1}\right],
	\label{eq:ej}\\
	M_j&=2N(\delta_{j0}-\delta_{j1})+2\bigl((N)_{j+1}\psi_{j+1}-2(N)_j\psi_j\bigr)\notag\\
	&\quad+(N)_{j+2}\nu_{j+2}-5(N)_{j+1}\nu_{j+1}+6(N)_j\nu_j,
	\label{eq:Mj}\\
	c_j&=M_j-\sum_{i=0}^j e_i e_{j-i}.\label{eq:cj}
\end{align}
Here $\delta_{jk}=1$ if $j=k$ and $0$ otherwise, and binomial coefficients outside
their natural ranges are zero. To obtain \eqref{eq:ej}, take the two terms in
$(1-p)\sum_k(N)_k m_k p^{k-1}$ and insert \eqref{eq:mk}.
In \eqref{eq:Mj}, the three disjoint terms come from the multiplier $1-5p+6p^2$;
they are written out in \eqref{eq:disj-allN} of Proposition~\ref{prop:disj-closed}, which
also gives a closed finite sum for the disjoint part of $\E(d^2)$.
Equation \eqref{eq:cj} is the Cauchy product for $\E(d)^2$.

For $j\ge2$, every term of $M_j$ contains $(N)_j$. The only term of degree $j+2$
in $N$ is $(N)_{j+2}\nu_{j+2}$, so $[N^{j+2}]M_j=\nu_{j+2}$.
The same leading-coefficient identity holds for $j=0,1$ by substitution.
The coefficient of $N^{j+2}$ in $\sum_i e_i e_{j-i}$ is the same:
\[
	\sum_{i=0}^j\frac{4(-1)^j\Cat_i\Cat_{j-i}}{i!(j-i)!}
	=\frac{4(-1)^j}{j!}\K_j=\nu_{j+2}.
\]
It follows that $\deg_N c_j\le j+1$. Also $e_i$ contains $(N)_i$. In each product
$e_i e_{j-i}$ the larger of the two falling factorials contains
$(N)_{\lceil j/2\rceil}$. The term $M_j$ contains it as well, including at $j=1$.
Thus $(N)_{\lceil j/2\rceil}\mid c_j$.

Inserting \eqref{eq:mk} into \eqref{eq:Ed-exact} gives
$(N)_km_k=2N(-1)^{k-1}\Cat_{k-1}\binom{N-1}{k-1}$, hence
\[
	\E(d)=2N(1-p)\sum_{j=0}^{N-1}(-1)^j\Cat_j\binom{N-1}{j}p^j,
\]
the formula of Theorem~\ref{thm:B}. The cyclic statistic $d^c=d+|X_n-X_1|$, studied
in~\cite{banic_elezovic_p5}, has $n$ edges with the same mean, so
$\E(d^c)=\E(d)/(1-p)$~\cite[(3.4)]{banic_elezovic_p1}; see
also~\cite[Section~2.3]{banic_elezovic_p5}. In this form the mean reads
\begin{equation}\label{eq:dc-catalan}
	\frac{\E(d^c)}N=2\sum_{j=0}^{N-1}(-1)^j\Cat_j\binom{N-1}{j}p^j.
\end{equation}
This holds at $n=2$ with the single edge counted twice. The exact mean in
\cite[Theorem~3.2]{banic_elezovic_p1} is another expression for \eqref{eq:Ed-exact}:
\[
	\E(d)=\frac{2N(n-1)}{n^N}\sum_{s=0}^{N-1}
	\binom{N-1}{s}\binom{s}{\lfloor s/2\rfloor}(n-2)^{N-1-s}.
\]
To recover it, use $\E(d)=(n-1)\mathcal T_{N,p}m$ and the coefficient
form of \eqref{eq:depoiss}. The Bessel formula for $m$ leaves the
coefficient of $t^{N-1}$ in $e^{(n-2)t}(I_0(2t)+I_1(2t))$. The coefficient
of $t^s$ in $I_0(2t)+I_1(2t)$ is $\binom{s}{\lfloor s/2\rfloor}/s!$,
by the even and odd Bessel series. The resulting product gives the displayed
sum, with $0^0=1$ when $n=2$.

For the linear statistic, substitution in \eqref{eq:ej} gives
$e_0=2N$, $e_1=-2N^2$ and $e_2=2N(N-1)^2$. Equation \eqref{eq:Mj} gives
$M_1=-2N(4N^2-2N+1)$ and $M_2=4N(N-1)(3N^2-4N+2)$.
Thus $c_1=M_1-2e_0e_1$ and $c_2=M_2-2e_0e_2-e_1^2$ yield
\begin{align}
	\E L&=2N^2p-2N(N-1)^2p^2+O_N(p^3),\label{eq:EL}\\
	\Var(d)&=2N(2N-1)p-4N(3N^2-4N+2)p^2+O_N(p^3).\label{eq:VarL}
\end{align}
Proposition~\ref{prop:sparse-full} in Appendix~\ref{app:tables} gives $c_j$ for $j\le8$.

\section{Integer structure of the second moment}\label{sec:integrality}

For $j\ge2$, equation \eqref{eq:Mj} shows that $M_j/(N)_j$ is a quadratic
in $N$. Its leading coefficient is $\nu_{j+2}$. Define $Q_j$ by
\begin{equation}\label{eq:Mj-canonical}
	M_j=8(-1)^j\frac{(N)_j}{j!}\,Q_j(N).
\end{equation}
We show that $Q_j$ has integer coefficients. The key is to consider when
the shared Poisson count is strictly between its two neighbours.

Let $X,Y,Z$ be iid $\Pois(t)$, with $X$ the shared cell, and put
\[
	\chi(t):=\E\bigl[(X-Y)^+(Z-X)^+\bigr],\qquad \omega_k:=(k-1)!\,[t^k]\chi(t)\quad(k\ge1).
\]

\begin{proposition}[Integrality]\label{prop:integrality}
	\begin{enumerate}
	\item[(i)] $\psi(t)=t+4\chi(t)$; in particular $(k-1)!\,\psi_k=4\omega_k$ for $k\ge2$.
	The numbers $\omega_k$ are integers, and $\K_k$ is even for $k\ge1$.
	\item[(ii)] For every $j\ge2$, with $\xi:=N-j$,
	\begin{equation}\label{eq:Qj-integer}
		Q_j(N)=\frac{\K_j}{2}\,\xi(\xi-1)+\Bigl(\frac{5j\K_{j-1}}{2}+(-1)^j\omega_{j+1}\Bigr)\xi
		+3j(j-1)\K_{j-2}-2(-1)^j j\,\omega_j ,
	\end{equation}
	and the three coefficients are integers. Hence $Q_j\in\Z[N]$, and
	$M_j(N)=8(-1)^j\binom NjQ_j(N)$ is divisible by $8$ for every integer $N\ge0$.
	\item[(iii)] The normalization \eqref{eq:Mj-canonical} cannot be improved uniformly in $j$.
	At $j=1$ the putative $Q_1(N)=N^2-N/2+1/4$ takes noninteger values at integers.
	At $j=2$ the polynomial $Q_2(N)=3N^2-4N+2$ has content one.
	\end{enumerate}
\end{proposition}

\begin{proof}
	\emph{The adjacent moment.}
	The product $|X-Y|\,|X-Z|$ equals $(X-Y)(X-Z)$ except when the two factors have
	opposite signs, when it exceeds $(X-Y)(X-Z)$ by $2|(X-Y)(X-Z)|$. Independence and
	the common mean give $\E[(X-Y)(X-Z)]=\E X^2-t^2=\Var X=t$. The factors have opposite
	signs on the events $Y<X<Z$ and $Z<X<Y$. The two have the same contribution by
	exchange of $Y$ and $Z$, and on the first the absolute product is $(X-Y)(Z-X)$.
	This gives $\psi=t+4\chi$. For $k\ge2$ the term $t$ does not contribute to
	$[t^k]\psi$, so $(k-1)!\,\psi_k=4(k-1)!\,[t^k]\chi=4\omega_k$.

	For integrality put $\tau(x,y,z)=(x-y)^+(z-x)^+$ and, with the multinomial coefficients
	$\binom{q}{x,y,z}=q!/(x!\,y!\,z!)$,
	\[
		S_q:=\sum_{x+y+z=q}\binom{q}{x,y,z}\tau(x,y,z),\qquad
		k!\,[t^k]\chi=\sum_{q=1}^{k}\binom kq(-3)^{k-q}S_q ,
	\]
	where the second equality comes from multiplying $\sum_q S_qt^q/q!$
	by $e^{-3t}$. The term $q=0$ vanishes.
	For $q\ge1$, write $C=\binom{q}{x,y,z}$. The identity
	$xC=q\binom{q-1}{x-1,y,z}$ shows that $q$ divides $xC$ when $x>0$,
	and this divisibility also holds at $x=0$. The same is true of $yC$
	and $zC$. By B\'ezout's identity, $q$ divides $\gcd(x,y,z)C$.
	Since $\gcd(x,y,z)$ divides $\tau(x,y,z)$, every summand of $S_q$ is a
	multiple of $q$. Finally
	\[
		\omega_k=\sum_{q=1}^k\binom{k-1}{q-1}(-3)^{k-q}\frac{S_q}{q}
	\]
	follows by dividing the Cauchy product by $k$. Each term is an integer.

	The summand $\binom ki\Cat_i\Cat_{k-i}$ of \eqref{eq:K-def} is invariant under $i\mapsto k-i$.
	For odd $k$ the terms pair off, and for $k=2s\ge2$ the unpaired term contains
	$\binom{2s}{s}=2\binom{2s-1}{s-1}$. So $\K_k$ is even for $k\ge1$.

	\emph{The quadratic.}
	For $j\ge2$ the diagonal term in \eqref{eq:Mj} is zero. Put $\xi=N-j$,
	so the two larger falling factorials are $(N)_j\xi$ and $(N)_j\xi(\xi-1)$.
	Thus
	\[
		M_j=(N)_j\bigl[\nu_{j+2}\,\xi(\xi-1)+(2\psi_{j+1}-5\nu_{j+1})\,\xi+6\nu_j-4\psi_j\bigr].
	\]
	By (i), $\psi_k=4\omega_k/(k-1)!$ for $k\ge2$, and by \eqref{eq:nuk}
	\[
		\nu_{j+2}=\tfrac{8(-1)^j}{j!}\cdot\tfrac{\K_j}{2},\quad
		-5\nu_{j+1}=\tfrac{8(-1)^j}{j!}\cdot\tfrac{5j\K_{j-1}}{2},\quad
		6\nu_j=\tfrac{8(-1)^j}{j!}\cdot3j(j-1)\K_{j-2},
	\]
	while $2\psi_{j+1}=8\omega_{j+1}/j!$ and $-4\psi_j=-16j\omega_j/j!$.
	Factoring out $8(-1)^j/j!$ gives \eqref{eq:Qj-integer}. Both $\K_j$ and
	$\K_{j-1}$ are even, so the coefficients of $1,\xi,\xi(\xi-1)$ are integers.
	Substitution of $\xi=N-j$ gives $Q_j\in\Z[N]$.

	\emph{No uniform improvement.}
	For $j=1$, dividing $M_1=-2N(4N^2-2N+1)$ by $-8N$ gives $Q_1$ above.
	For $j=2$, the coefficients of $3N^2-4N+2$ have greatest common divisor one.
\end{proof}

For example, at $j=2$ the values $\K_0=1$, $\K_1=2$, $\K_2=6$, $\omega_2=0$ and
$\omega_3=1$ in \eqref{eq:Qj-integer} give $Q_2(N)=3N^2-4N+2$.
The leading coefficient of $Q_j$ is $\K_j/2$.
For individual $j$ more can hold. All values of $M_2(N)=4N(N-1)(3N^2-4N+2)$ are
divisible by $24$, since $3N^2-4N+2\equiv2-N\pmod3$. In the table of
Appendix~\ref{app:tables}, $Q_6$ and $Q_{10}$ have contents $2$ and $10$.

\begin{corollary}[Denominators of the variance coefficients]\label{cor:variance-den}
	For every $j\ge2$,
	\[
		c_j=\frac{8}{j!}\,(N)_{\lceil j/2\rceil}\,\Lambda_j(N),\qquad \Lambda_j\in\Z[N],
	\]
	so every prime factor of the denominator of the rational content $\kappa_j$ of
	$c_j/(N)_{\lceil j/2\rceil}$ is at most $j$. Here the content is the positive
	rational factor obtained on writing the polynomial as a primitive integer
	polynomial times a positive rational. For a prime $\ell\ge3$,
	\[
		\frac{\ell!}{8}\,c_\ell\equiv N\,(N)_\ell\pmod{\ell\,\Z[N]},
	\]
	and $\ell$ divides the denominator of $\kappa_\ell$ exactly once.
\end{corollary}

\begin{proof}
	By \eqref{eq:ej}, $i!\,e_i=2\eta_i$ with
	$\eta_i:=(-1)^i\bigl[\Cat_i(N)_{i+1}+i\,\Cat_{i-1}(N)_i\bigr]\in\Z[N]$, so by
	\eqref{eq:cj}
	\[
		\widehat c_j:=\frac{j!}{8}\,c_j=(-1)^j(N)_jQ_j-\frac12\sum_{i=0}^{j}\binom ji\eta_i\eta_{j-i}.
	\]
	The sum is even, since the terms $i$ and $j-i$ are equal and for $j=2s$ the middle term contains
	$\binom{2s}{s}$. With Proposition~\ref{prop:integrality}, $\widehat c_j\in\Z[N]$. It is
	divisible in $\Q[N]$ by the monic polynomial $(N)_{\lceil j/2\rceil}$
	(Section~\ref{sec:main}), hence also in $\Z[N]$.

	Let $\ell\ge3$ be prime and work modulo $\ell$. In the integer sum for
	$\omega_{\ell+1}$, the factor $\binom{\ell}{q-1}$ leaves only $q=1$ and
	$q=\ell+1$. The first term is zero since $\tau$ vanishes at total one.
	In $S_{\ell+1}$ the numerator of each multinomial coefficient has one
	factor $\ell$. Unless one part is at least $\ell$, its denominator has
	none and the coefficient vanishes modulo $\ell$. The only triple left
	with $y<x<z$ is $(1,0,\ell)$. Its contribution is $(\ell+1)(\ell-1)$,
	so $S_{\ell+1}\equiv(\ell+1)(\ell-1)\equiv-1\pmod\ell$.
	The integer $S_{\ell+1}/(\ell+1)$ is congruent to $(\ell+1)\cdot S_{\ell+1}/(\ell+1)=S_{\ell+1}$
	modulo $\ell$, because $\ell+1\equiv1$. Hence $\omega_{\ell+1}\equiv S_{\ell+1}/(\ell+1)\equiv-1$.

	The identity $(1+z)^\ell\equiv1+z^\ell$ gives
	$\binom{2\ell}{\ell}\equiv2$, hence $\Cat_\ell\equiv2$.
	In $\K_\ell$ only the two endpoint terms survive, giving
	$\K_\ell/2\equiv\Cat_\ell\equiv2$. As $\xi=N-\ell\equiv N$,
	\eqref{eq:Qj-integer} now gives $Q_\ell\equiv2N(N-1)+N=2N^2-N$.
	In the convolution for $\widehat c_\ell$, only $i=0,\ell$ survive.
	Here $\eta_0=N$ and
	$\eta_\ell\equiv-\Cat_\ell(N)_{\ell+1}\equiv-2N(N)_\ell$.
	Thus
	\[
		\widehat c_\ell\equiv-(N)_\ell(2N^2-N)+2N^2(N)_\ell
		=N(N)_\ell.
	\]
	This polynomial has leading coefficient one modulo $\ell$, so the content
	of $\widehat c_\ell$ is prime to $\ell$. Dividing by the monic falling
	factorial preserves the content by Gauss's lemma. Multiplication by $8/\ell!$
	adds exactly one factor of $\ell$ to its denominator.
\end{proof}

\section{Unequal cell probabilities}\label{sec:general-null}

In this section $\mathbf p=(p_1,\ldots,p_n)$ is a general vector of cell probabilities,
$X$ has law $\mathrm{Mult}(N;\mathbf p)$, and $\varepsilon=\max_i p_i$.

\begin{proposition}[Small cell probabilities]\label{prop:general-null}
	For fixed $N$ as $\varepsilon\to0$, put
	\[
		\beta=N(p_1+p_n),\qquad \alpha=N(N-1)\sum_{j=1}^{n-1}p_jp_{j+1}.
	\]
	Then
	\begin{equation}\label{eq:general-first}
		\E(d)=2N-\beta-2\alpha+O_N(\varepsilon^2),\qquad
		\Var(d)=\beta+4\alpha+O_N(\varepsilon^2).
	\end{equation}
\end{proposition}

Here $\alpha$ and $\beta$ are $O_N(\varepsilon)$, but they need not be of order $\varepsilon$.
For instance, if the cell probabilities alternate between orders $\varepsilon$ and
$\varepsilon^3$, then $\alpha=O_N(\varepsilon^3)$ is smaller than the remainder.

\begin{proof}
	Label the observations. Let $B$ be the number that land at either boundary and
	let $A$ count unordered pairs of different observations in adjacent cells.
	Each observation has boundary probability $p_1+p_n$, and each pair has adjacency
	probability $2\sum_j p_jp_{j+1}$. Thus $\E B=\beta$ and $\E A=\alpha$.

	The event $A+B\ge2$ has probability $O_N(\varepsilon^2)$. To see this, fix two
	distinct contributions to $A+B$. Two boundary observations have probability at most
	$(2\varepsilon)^2$. A boundary observation and an adjacent pair satisfy the same
	bound, also when the boundary observation is part of the pair. In that case, condition
	on its cell and use that its partner must land in a neighbouring cell. For two
	disjoint adjacent pairs the bound follows by independence. For two pairs sharing
	one observation, condition on the cell of that observation. Both partners must
	land in one of at most two neighbouring cells, independently. There are only
	$O_N(1)$ choices for the two contributions.

	When $A+B\le1$, equation \eqref{eq:min-identity} gives $L=B+2A$ and $L^2=B+4A$.
	In particular, if $A=1$, the two adjacent cells contain one observation each,
	since any extra observation in those cells would give another pair. On the event
	$A+B\ge2$ all three variables $A,B,L$ are bounded in terms of $N$. Taking expectations
	gives $\E L=\beta+2\alpha+O_N(\varepsilon^2)$ and $\E L^2=\beta+4\alpha+O_N(\varepsilon^2)$.
	As $\alpha+\beta=O_N(\varepsilon)$, the square of $\E L$ is $O_N(\varepsilon^2)$.
	Now use $d=2N-L$.
\end{proof}

For the uniform law, $\beta=2N/n$ and $\alpha=N(N-1)(n-1)/n^2$, and
\eqref{eq:general-first} reproduces the first terms of \eqref{eq:EL} and \eqref{eq:VarL}.
The two events enter the variance with weights $1^2$ and $2^2$, which explains why
its leading coefficient differs from that of $\E L$.

For exact formulas, give cell $i$ the independent Poisson count of mean $\theta p_i$.
The sum has law $\Pois(\theta)$, and conditioning it on $N$ gives
$\mathrm{Mult}(N;\mathbf p)$. Therefore the coefficient inversion in \eqref{eq:depoiss}
also applies with total rate $\theta$.

\begin{proposition}[Exact de-Poissonization for unequal probabilities]\label{prop:general-exact}
	Write $\Ep_\theta$ for expectation under the independent model. For any function
	$\Phi$ of the counts whose multinomial expectations grow at most exponentially in $N$,
	\[
		\E_N[\Phi]=N!\,[\theta^N]\bigl(e^\theta\,\Ep_\theta[\Phi]\bigr)
		=\sum_{k=0}^{N}(N)_k\,[\theta^k]\,\Ep_\theta[\Phi].
	\]
	For $\Phi=d$ and $\Phi=d^2$,
	\begin{align*}
		\Ep_\theta[d]&=\sum_{j=1}^{n-1}m(\theta p_j,\theta p_{j+1}),\\
		\Ep_\theta[d^2]&=\sum_{j=1}^{n-1}\bigl[\theta(p_j+p_{j+1})+\theta^2(p_{j+1}-p_j)^2\bigr]
		+2\sum_{j=1}^{n-2}\psi(\theta p_j,\theta p_{j+1},\theta p_{j+2})\\
		&\quad+2\!\!\sum_{1\le j,\ j+2\le k\le n-1}\!\!m(\theta p_j,\theta p_{j+1})\,
		m(\theta p_k,\theta p_{k+1}),
	\end{align*}
	where $m(a_1,a_2)=\E|Y_2-Y_1|$ and
	$\psi(a_1,a_2,a_3)=\E(|Y_2-Y_1||Y_3-Y_2|)$ for independent Poisson counts
	$Y_1,Y_2,Y_3$ with means $a_1,a_2,a_3$. For equal means, $m(t,t)=m(t)$ and
	$\psi(t,t,t)=\psi(t)$ are the functions of \eqref{eq:local-moments}.
\end{proposition}

\begin{proof}
	The Poisson mixture is $\Ep_\theta[\Phi]=e^{-\theta}\sum_N\E_N[\Phi]\theta^N/N!$.
	Multiplication by $e^\theta$ and extraction of $[\theta^N]$ give the first
	formula. Expanding that product gives the falling factorials as in
	\eqref{eq:depoiss}. For $d^2$, separate squared differences, adjacent pairs
	and disjoint pairs, as in \eqref{eq:Ed2-pois}. A squared difference on edge $j$
	has expectation equal to its variance $\theta(p_j+p_{j+1})$ plus the square
	of its mean $\theta(p_{j+1}-p_j)$. Adjacent edges give $\psi$, and disjoint
	edges give a product of means.
\end{proof}

\begin{corollary}[Smooth profiles]\label{cor:smooth}
	Let $f>0$ on $[0,1]$ with $\int_0^1f=1$, and let $p_i=f(i/n)/Z_n$ with
	$Z_n=\sum_{i=1}^n f(i/n)$. Fix $N$.
	\begin{enumerate}
	\item[(i)] If $f\in C^1[0,1]$, then
	\[
		\Var(d)=\frac{N(f(0)+f(1))+4N(N-1)\int_0^1 f(x)^2\,dx}{n}+O_N(n^{-2}).
	\]
	\item[(ii)] If $f\in C^2[0,1]$, the reference-centred statistic
	$d_{\mathbf p}=\sum_{j=1}^{n-1}|D_j-N(p_{j+1}-p_j)|$ of~\cite{banic_elezovic_p3} satisfies
	\[
		\E(d_{\mathbf p})-\E(d)=\frac{N}{n}\int_0^1|f'(x)|\,dx+O_N(n^{-2}).
	\]
	\end{enumerate}
\end{corollary}

\begin{proof}
	(i) Riemann sums give $Z_n=n+O(1)$, and the mean value theorem gives
	$f(1/n)=f(0)+O(n^{-1})$ and $f(j/n)f((j+1)/n)=f(j/n)^2+O(n^{-1})$ uniformly in $j$.
	Hence $p_1+p_n=(f(0)+f(1))/n+O(n^{-2})$ and
	$\sum_jp_jp_{j+1}=n^{-1}\int_0^1 f^2+O(n^{-2})$. As $\varepsilon=O(n^{-1})$,
	Proposition~\ref{prop:general-null} gives the claim.

	(ii) On an edge whose two cells are empty, the shift adds $N|p_{j+1}-p_j|$ exactly.
	At most $2N$ edges have an occupied end cell. On each, the error in using that same
	contribution is at most $2N|p_{j+1}-p_j|=O_N(n^{-2})$, by the triangle inequality and
	the mean value theorem. Hence $\E(d_{\mathbf p})-\E(d)=N\sum_j|p_{j+1}-p_j|+O_N(n^{-2})$.
	Finally, $f((j+1)/n)-f(j/n)=n^{-1}f'(j/n)+O(n^{-2})$ uniformly, and the Riemann sum
	for $|f'|$ has error $O(n^{-1})$.
\end{proof}

\appendix
\section{Coefficient tables and a finite sign check}\label{app:tables}

\begin{proposition}[Variance coefficients through $p^{8}$]\label{prop:sparse-full}
	For the uniform law with $N$ fixed and $p=1/n$, $\Var(d)=\sum_{j\ge1}c_j(N)p^j$ with
	\begin{align*}
		c_1&=2N(2N-1),\\
		c_2&=-4N(3N^2-4N+2),\\
		c_3&=\tfrac{8}{3}N(N-1)(11N^2-25N+18),\\
		c_4&=-\tfrac{1}{3}N(N-1)(169N^3-853N^2+1534N-984),\\
		c_5&=\tfrac{1}{15}N(N-1)(N-2)(1291N^3-8582N^2+20387N-17340),\\
		c_6&=-\tfrac{2}{45}N(N-1)(N-2)\\
		   &\qquad\qquad\times(2429N^4-26814N^3+115990N^2-232767N+182160),\\
		c_7&=\tfrac{1}{630}(N)_4(72255N^4-953114N^3+4986909N^2-12211522N+11742360),\\
		c_8&=-\tfrac{1}{5040}(N)_4\bigl(533765N^5-10185462N^4+81257935N^3\\
		   &\qquad\qquad -337427598N^2+725391960N-641995200\bigr).
	\end{align*}
\end{proposition}

The coefficients are obtained by inserting \eqref{eq:mk}, \eqref{eq:nuk} and
\eqref{eq:psik} into \eqref{eq:Mj} and \eqref{eq:cj}. The following compact
table gives the corresponding second-moment quadratics. It lists $Q_j$ for
$M_j=8(-1)^j\binom Nj Q_j(N)$.
\[
\begin{array}{c|l@{\qquad}c|l}
j&Q_j(N)&j&Q_j(N)\\ \hline
2&3N^2-4N+2 & 7&5567N^2-43884N+97853\\
3&11N^2-25N+18 & 8&30874N^2-292797N+764280\\
4&46N^2-157N+164 & 9&178148N^2-1967371N+5850153\\
5&212N^2-1011N+1445 & 10&1061860N^2-13323610N+44284280\\
6&1054N^2-6626N+12144 &&
\end{array}
\]

The finite check in Lemma~\ref{lem:top} uses $H_q=q!G_q$ and $P_N=N!\psi_N$.
Equation \eqref{eq:psik} gives
$P_N=\sum_{q=0}^N\binom Nq(-3)^{N-q}H_q$. In $H_q$, the weight of each
term is the integer multinomial coefficient for $(x,y,z)$. By \eqref{eq:nuk}
the integer whose positivity is required is
\[
	(-1)^NN!(6\nu_N-4\psi_N)=24N(N-1)\K_{N-2}-4(-1)^N P_N .
\]
Its minimum for $2\le N\le22$ is $48$, attained at $N=2$. A short Python script,
\texttt{check-lemma-4-2.py}, provided as supplementary material, evaluates these
integers in exact integer arithmetic and also checks the two starting inequalities
of the proof ($\K_{11}\ge6\K_{10}$ and \eqref{eq:top-sufficient} at $N=23$).

\section{The disjoint term}\label{app:disjoint}

The disjoint part of $\E(d^2)$ is $(n-2)(n-3)\mathcal T_{N,p}\nu$.
Using \eqref{eq:depoiss} and \eqref{eq:m-bessel} gives a finite sum.

\begin{proposition}[Bessel-square closed form]\label{prop:disj-closed}
	For $N\ge2$,
	\begin{equation}\label{eq:disj-closed}
		\text{\emph{disjoint}}=(n-2)(n-3)\,\frac{4\,N!}{n^{N}}
		\sum_{r=0}^{N-2}\frac{u_r}{r!}\,\frac{(n-4)^{\,N-2-r}}{(N-2-r)!},
	\end{equation}
	where
	$u_r=\sum_{s=0}^{r}\binom rs\binom{s}{\lfloor s/2\rfloor}\binom{r-s}{\lfloor(r-s)/2\rfloor}
	=r!\,[t^r](I_0+I_1)^2(2t)$, and $0^0:=1$ at $n=4$. Moreover, order by order in $p$,
	\begin{equation}\label{eq:disj-allN}
		[p^k]\,\text{\emph{disjoint}}
		=4(-1)^k\Bigl[\tfrac{(N)_{k+2}}{k!}\K_k+5\tfrac{(N)_{k+1}}{(k-1)!}\K_{k-1}
		+6\tfrac{(N)_k}{(k-2)!}\K_{k-2}\Bigr],\qquad k\ge2.
	\end{equation}
\end{proposition}

\begin{proof}
	In \eqref{eq:depoiss}, the disjoint term requires the coefficient of
	$t^N$ in $4t^2e^{(n-4)t}(I_0(2t)+I_1(2t))^2$.
	The coefficient of order $r$ in the Bessel square is $u_r/r!$.
	It is multiplied by the coefficient of order $N-2-r$ in the exponential,
	giving \eqref{eq:disj-closed}. For \eqref{eq:disj-allN}, the coefficient of $p^k$ in
	$(1-5p+6p^2)\sum_{r\ge2}(N)_r\nu_rp^{r-2}$ is
	$(N)_{k+2}\nu_{k+2}-5(N)_{k+1}\nu_{k+1}+6(N)_k\nu_k$, and substituting \eqref{eq:nuk}
	completes the proof.
\end{proof}

The finite sum \eqref{eq:disj-closed} is the disjoint moment
of~\cite[Corollary~4.3 and Proposition~4.2]{banic_elezovic_p2}, written in another
variable. There $\E|D_1||D_3|=\sum_{i}\binom Ni(4/n)^i(1-4/n)^{N-i}h(i)$, with
$\sum_i h(i)z^i/i!=(z^2/4)\bigl(I_0(z/2)+I_1(z/2)\bigr)^2$. The substitution $z=4t$ turns
this sum into the right-hand side of \eqref{eq:disj-closed} divided by $(n-2)(n-3)$.
The order-by-order form \eqref{eq:disj-allN} is new.

{\small\raggedright

}

\end{document}